\documentclass[11pt]{amsart}

\usepackage{amsmath,amssymb,amsthm}
\usepackage{enumerate}
\usepackage[margin=1.1in]{geometry}
\usepackage[colorlinks=true,linkcolor=blue,citecolor=blue,urlcolor=blue]{hyperref}

\newtheorem{theorem}{Theorem}[section]
\newtheorem{lemma}[theorem]{Lemma}

\newtheorem*{maintheorem}{Main Theorem}
\theoremstyle{definition}
\newtheorem{definition}[theorem]{Definition}
\newtheorem{notation}[theorem]{Notation}
\newtheorem{question}[theorem]{Question}
\theoremstyle{remark}
\newtheorem{remark}[theorem]{Remark}

\newcommand{\kk}{\Bbbk}
\newcommand{\N}{\mathbb{N}}
\newcommand{\Z}{\mathbb{Z}}
\newcommand{\PP}{\mathcal{P}}
\newcommand{\F}{\mathcal{F}}
\newcommand{\Hc}{\mathcal{H}}
\newcommand{\gr}{\operatorname{gr}}
\newcommand{\trdeg}{\operatorname{trdeg}}
\newcommand{\Q}{Q}

\begin{document}

\title[Dixmier property for tensor products of Poisson surface algebras]{The
Dixmier property for tensor products of Poisson surface algebras}

\author{Zahra Nazemian}
\address{Department of Mathematics and Scientific Computing, University of Graz, \newline 8010 Graz, Austria}
\email{zahra.nazemian@uni-graz.at}


\begin{abstract}
Let $\kk$ be an algebraically closed field of characteristic zero. Let
$\Omega_1,\dots,\Omega_d\in\kk[x,y,z]$ be homogeneous polynomials of degree
$\geq 5$, each with an isolated singularity, and let $\xi_1,\dots,\xi_d\in\kk$.
We prove that the Poisson algebra
$P_{\Omega_1-\xi_1}\otimes\cdots\otimes P_{\Omega_d-\xi_d}$ is Dixmier, that is,
every injective Poisson endomorphism of it is bijective, with no assumption on
the degrees. This answers a question of Huang, Nazemian, Tang, Wang, Wang and
Zhang, who proved the case where the degrees are pairwise distinct. The proof
is by induction on the number of distinct degrees. Its main new ingredients are
a classification of the nontrivial good negatively-$\N$ $w$-filtrations of the
tensor product for $w$ the smallest value of $\deg\Omega_j-3$ (there are exactly
$2^m-1$ of them, where $m$ is the number of factors of minimal degree), and a
rank invariant which recovers the size of the corresponding subset of factors.
\end{abstract}

\maketitle

\section{Introduction}

Throughout, $\kk$ is an algebraically closed field of characteristic zero, and
all algebras, tensor products and morphisms are over $\kk$. A (commutative)
Poisson algebra $A$ is called \emph{Dixmier} if every injective Poisson algebra
endomorphism of $A$ is bijective.
The Dixmier property goes back to Dixmier's question whether every endomorphism
of a Weyl algebra is an automorphism~\cite{Dix}, and its Poisson analogue for
the standard Poisson polynomial algebras; both were shown to be stably
equivalent to the Jacobian conjecture~\cite{Tsu,Bav,BKK}, which made them a
natural route towards it. In July 2026 Alp\"oge announced an explicit
counterexample to the Jacobian conjecture in dimension three, found with AI
assistance and since verified formally~\cite{Alp,Gao}, so these conjectures
fail as well, at least in sufficiently large rank. The Dixmier property is thus
no longer automatic, and establishing it for specific families of Poisson
algebras, as in \cite{HTWZ,HNTWWZ} and in the present paper, is a genuine
result.

Let $A:=\kk[x,y,z]$ with the Adams grading $\deg x=\deg y=\deg z=1$, and let
$\Omega\in A$ be homogeneous. The Poisson algebra $A_\Omega$ is $A$ with bracket
\begin{equation}
 \label{q1} \tag{E1} 
\{f,g\}=\det\begin{pmatrix} f_x & f_y & f_z\\ g_x & g_y & g_z\\
\Omega_x & \Omega_y & \Omega_z\end{pmatrix},
\qquad\text{so}\quad \{x,y\}=\Omega_z,\ \{y,z\}=\Omega_x,\ \{z,x\}=\Omega_y .
\end{equation}
The element $\Omega$ is Poisson central, and for $\xi\in\kk$ one defines
$P_{\Omega-\xi}:=A_\Omega/(\Omega-\xi)$. We say $\Omega$ is an \emph{i.s.\
potential} if $A/(\Omega_x,\Omega_y,\Omega_z)$ is finite dimensional, where "i.s." stands for isolated singularity. By
\cite[Theorem~0.9]{HTWZ}, if $\Omega$ is an i.s.\ potential of degree $\geq 5$
then $P_{\Omega-\xi}$ is Dixmier for every $\xi\in\kk$.

In \cite[Theorem~0.2]{HNTWWZ} it is proved that
$P_{\Omega_1-\xi_1}\otimes\cdots\otimes P_{\Omega_d-\xi_d}$ is Dixmier whenever
$\Omega_1,\dots,\Omega_d$ are i.s.\ potentials of \emph{pairwise distinct}
degrees $\geq 5$. The following question is asked there.

\begin{question}[{\cite[Question~0.3(1)]{HNTWWZ}}]\label{q}
Let $\Omega_1,\dots,\Omega_d$ be i.s.\ potentials of degree $\geq 5$ and
$\xi_1,\dots,\xi_d\in\kk$. Is $P_{\Omega_1-\xi_1}\otimes\cdots\otimes
P_{\Omega_d-\xi_d}$ Dixmier?
\end{question}

In \cite{HNTWWZ}, the distinctness of the degrees guarantees that the tensor
product has a \emph{unique} nontrivial negatively-$\N$ $w$-filtration for a
suitable $w$ (see \cite[Lemma~3.3]{HNTWWZ}). This uniqueness fails as soon as
two degrees coincide. We answer the question in full.

\begin{maintheorem} \label{maintheorem1}
Let $d\geq1$, let $\Omega_1,\dots,\Omega_d$ be i.s.\ potentials of degree
$\geq 5$, not necessarily distinct, and let $\xi_1,\dots,\xi_d\in\kk$. Then
$P_{\Omega_1-\xi_1}\otimes\cdots\otimes P_{\Omega_d-\xi_d}$ is Dixmier. In
particular $P_{\Omega_1}\otimes\cdots\otimes P_{\Omega_d}$ is Dixmier.
\end{maintheorem}


\medskip\noindent\textbf{Strategy.}
Let $n:=\min_{1 \leq j \leq d}\deg\Omega_j-3\geq2$ and let $G$ be the set of indices $1 \leq j \leq d$ with
$\deg\Omega_j=n+3$. Put $w:=n$ and $P:=\bigotimes_{1 \leq j \leq d}P_{\Omega_j-\xi_j}$. The
Adams filtration of a factor of larger degree is \emph{not} a $w$-filtration
(Lemma~\ref{lem:large}), so such factors can only sit in filtration degree $0$.
Consequently, for every nonempty subset $S\subseteq G$ there is a filtration
$\Hc^S$ of $P$ which equips the factors indexed by $S$ with their Adams
filtration and leaves all other factors in degree $0$, and these $2^{|G|}-1$
filtrations are \emph{all} the nontrivial good negatively-$\N$ $w$-filtrations
of $P$ (Theorem~\ref{thm:classification}). Pulling back along an injective
Poisson endomorphism $\phi$ sends each of them to one of them, and a rank
invariant (Section~\ref{sec:rank}) shows that $\phi$ preserves the size of $S$.
A transcendence degree count then shows that $\phi$ permutes the minimal-degree
factors and preserves the product $A_{G^c}$ of the remaining ones. The latter
product has fewer distinct degrees, so induction applies to it, and the
rigidity result \cite[Lemma~7.6(2)]{HTWZ} together with a centralizer argument
finishes the proof (Section~\ref{sec:proof}).

\section{Preliminaries}

We recall the notions from \cite{HTWZ,HNTWWZ} that we need.

\begin{definition}[{\cite[Definition~2.2]{HTWZ}}] \label{2.1}
Let $A$ be a Poisson algebra and $w\in\Z$. A \emph{$w$-filtration} of $A$ is a
family $\F=\{\F_i(A)\}_{i\in\Z}$ of subspaces such that
\begin{enumerate}
\item[(F1)] $\F_i(A)\supseteq\F_{i+1}(A)$ for all $i$, and
$1\in\F_0(A)\setminus\F_1(A)$;
\item[(F2)] $A=\bigcup_i\F_i(A)$ and $\bigcap_i\F_i(A)=0$;
\item[(F3)] $\F_i(A)\F_j(A)\subseteq\F_{i+j}(A)$;
\item[(F4)] $\{\F_i(A),\F_j(A)\}\subseteq\F_{i+j-w}(A)$.
\end{enumerate}
It is \emph{negatively-$\N$} if $\F_i(A)=0$ for all $i\geq1$, \emph{good} if
$\gr_\F A:=\bigoplus_i\F_i(A)/\F_{i+1}(A)$ is a domain, and \emph{trivial} if
$\F_0(A)=A$.
\end{definition}

The associated graded algebra $\gr_\F A$ of a $w$-filtration is a
\emph{$w$-graded} Poisson algebra, i.e.\ $\{(\gr A)_i,(\gr
A)_j\}\subseteq(\gr A)_{i+j-w}$, where $ \gr
A_i := \bigoplus_{t \geq i}\F_t(A)/\F_{t+1}(A)$. For $\bar a\in(\gr A)_i$ and
$\bar b\in(\gr A)_j$, the bracket $\{\bar a,\bar b\}$ is the class of $\{a,b\}$
in $\F_{i+j-w}/\F_{i+j-w+1}$.

\begin{definition}[{\cite[Definition~1.1]{HTWZ}}] \label{defofv}
Let $A$ be a Poisson domain and $w\in\Z$. A map $\nu\colon A\to\Z\cup\{\infty\}$
is a \emph{$w$-valuation} if for all $a,b\in A$:
(1) $\nu(a)=\infty\iff a=0$; (2) $\nu(\kk^\times)=0$;
(3) $\nu(ab)=\nu(a)+\nu(b)$; (4) $\nu(a+b)\geq\min\{\nu(a),\nu(b)\}$;
(5) $\nu(\{a,b\})\geq\nu(a)+\nu(b)-w$.
\end{definition}

By \cite[Lemma~2.6]{HTWZ}, the rule $\F_i=\{a:\nu(a)\geq i\}$ gives a bijection
between $w$-valuations and good $w$-filtrations. Under this bijection,
negatively-$\N$ filtrations correspond to valuations with $\nu(a)\leq0$ for all
$a\neq0$. We call these \emph{negatively-$\N$ $w$-valuations}. We write
$\F_0(\nu)=\{a:\nu(a)\geq0\}$; it is a Poisson subalgebra, provided that $w \leq 0$. 
When $ \nu$ is negatively-$\N$ $w$-valuations, then clearly  $\F_0(\nu)=\{a:\nu(a) = 0\}$. 

\begin{lemma}\label{lem:pullback}
Let $\nu$ be a negatively-$\N$ $w$-valuation on a Poisson domain $B$ and let
$\phi\colon C\to B$ be an injective Poisson algebra morphism. Then
$\nu\circ\phi$ is a negatively-$\N$ $w$-valuation on $C$. If
$\nu\circ\phi=\nu'$ then $\phi(\F_0(\nu'))\subseteq\F_0(\nu)$.
\end{lemma}

\begin{proof}
Axiom (1) of Definition \ref{defofv} for $\nu\circ\phi$ holds because $\phi$ is injective. Axioms (2)--(5)
and $\nu\circ\phi\leq0$ on $C\setminus\{0\}$ hold because $\phi$ is a unital
Poisson algebra morphism. The last statement is immediate.
\end{proof}

For $n\geq0$ and $\xi\in\kk$ let $\PP_{n,\xi}$ be the class of Poisson algebras
$P_{\Omega-\xi}$ with $\Omega$ an i.s.\ potential of degree $n+3$. The Adams
grading induces the filtration
$\F^c_i(P_{\Omega-\xi})=\{f+(\Omega-\xi):\deg f\leq -i\}$, which satisfies
$\gr_{\F^c}P_{\Omega-\xi}\cong P_\Omega$ and $\F^c_0=\kk$. It is an
$n$-filtration because $\deg\{f,g\}\leq\deg f+\deg g+n$. Each
$P_{\Omega-\xi}$ is a domain of transcendence degree $2$.

We shall use the following facts from the literature.

\begin{enumerate}[(P1)]
\item\label{P1} \cite[Lemma~1.14(3)]{HNTWWZ}, \cite[Lemma~4.8]{HTWZ}: if
$B\in\PP_{n,\xi}$ with $n>0$, then $\F^c$ is the unique nontrivial good
negatively-$\N$ $n$-filtration of $B$ (note that when $\xi=0 $, then $\F^c$ coincide with ${\mathbf F}^{-Id}$ defined in 
\cite{HNTWWZ}, \cite{HTWZ}).
\item\label{P2} \cite[Lemma~1.14(4)]{HNTWWZ}, \cite[Lemma~7.6(2)]{HTWZ}: if
$n\geq1$, $B\in\PP_{n,\xi}$, $B'\in\PP_{n,\xi'}$ and $\phi\colon B\to B'$ is an
injective Poisson algebra morphism, then $\phi$ is bijective.
\item\label{P3} If $\Omega$ is an i.s.\ potential of degree $\geq4$, the Poisson
center of the fraction field $\Q(P_\Omega)$ is $\kk$. This is hypothesis (iv)
of \cite[Lemma~3.3]{HNTWWZ}, verified in the proof of
\cite[Lemma~3.4]{HNTWWZ}.
\item\label{P4} \cite[Lemma~3.1]{HNTWWZ}: if $A,B$ are Poisson domains and the
Poisson center of $\Q(A)$ is $\kk$, then every nonzero Poisson ideal of
$A\otimes B$ contains a pure tensor $a\otimes b$ with $a\neq0\neq b$.
\item\label{P5} \cite[Lemma~2.8]{HTWZ}: let $\F'\subseteq\F$ be good
$w$-filtrations of $A$, meaning $\F'_i\subseteq\F_i$ for all $i$. Then there is
a natural graded Poisson morphism $\gr_{\F'}A\to\gr_\F A$, and if it is
injective then $\F'=\F$.
\end{enumerate}

Since $\kk$ is algebraically closed, the tensor product of two domains is a
domain \cite[Lemma~1.1(1)]{HNWZ}. We also use freely that for subsets $U,V$ of a
finite index set $J$, the tensor subalgebras satisfy $A_U\cap A_V=A_{U\cap V}$
inside $\bigotimes_{j\in J} A_j$ (with $A_\emptyset=\kk$); this follows by choosing
bases of the $A_j$ that contain $1$.  When $A, B$ are two Poisson commutative algebras, so is naturally 
$A \otimes  B$, with the bracket $ \{ a\otimes b, a'\otimes b' \} = aa' \otimes  \{ b,  b' \}  + \{ a,  a' \}  \otimes  bb' $. We always mean 
this bracket, while refering to tensor products.

\begin{lemma}\label{lem:pure}
Let $A_1,\dots,A_m$ and $B$ be Poisson domains with the Poisson center of
$\Q(A_i)$ equal to $\kk$ for each $i$. Then every nonzero Poisson ideal $I$ of
$A_1\otimes\cdots\otimes A_m\otimes B$ contains a pure tensor
$a_1\otimes\cdots\otimes a_m\otimes b$ with all factors nonzero.
\end{lemma}

\begin{proof}
Induction on $m$. For $m=1$ this is (P\ref{P4}). Let $m\geq2$ and put
$C:=A_2\otimes\cdots\otimes A_m\otimes B$, a Poisson domain. By
(P\ref{P4}) applied to $A_1\otimes C$, the ideal $I$ contains some $a\otimes c$
with $a\neq0 \in A_1$ and $0\neq c \in C$. Let
\[
J:=\{c\in C:\ a\otimes c\in I\text{ for some }a\in A_1\setminus\{0\}\}.
\]
Then $J$ is an ideal of $C$, indeed if $ e,  c, c' \in C$, there exists $a, a' \in A_1$ such that 
$a\otimes c,\ a'\otimes c'\in I$, thus as $I$ is an ideal, we have: 
$$aa'\otimes(c+c') = aa'\otimes c + aa'\otimes c' = (a'\otimes 1) (a\otimes c) + (a\otimes 1) (a'\otimes c') \in I$$ 
which shows $ c+ c' \in J$. Also  $ (1\otimes e) ( a\otimes c) = a\otimes ec\in I$, that is $ ec \in J$. Moreover $J$ is  a Poisson
ideal, since $\{1\otimes e,a\otimes c\}=a\otimes\{e,c\}$. It is nonzero because
$c\in J$. By induction, recalling that $C=A_2\otimes\cdots\otimes A_m\otimes B$,  $J$ contains a pure tensor
$a_2\otimes\cdots\otimes a_m\otimes b$ with all factors nonzero, so
$a\otimes a_2\otimes\cdots\otimes a_m\otimes b\in I$ for some $a\neq0$.
\end{proof}

For a Poisson algebra $C$ we write $Z(C)$ for its Poisson center.

\begin{lemma}\label{lem:center}
\begin{enumerate}[\rm(1)]
\item Let $B,C$ be Poisson algebras with $Z(C)=\kk$. Then the set of elements of
$B\otimes C$ that Poisson commute with $1\otimes C$ is $B\otimes1$.
\item If $Z(B)=\kk=Z(C)$, then $Z(B\otimes C)=\kk$.
\item If $A=P_{\Omega-\xi}$ with $\Omega$ an i.s.\ potential of degree $\geq4$,
then $Z(A)=\kk$.
\end{enumerate}
Consequently $Z(A_U)=\kk$ for every $U\subseteq[d]$ in the setting of
Notation~\ref{not} below (with $A_\emptyset=\kk$).
\end{lemma}

\begin{proof}
(1) Let $(e_i)$ be a finite set of  linearly independent elements of $B$ and write
$z=\sum_ie_i\otimes c_i\in B\otimes C$. For $c\in C$,
$\{1\otimes c,z\}=\sum_ie_i\otimes\{c,c_i\}$. If this vanishes for all $c$, then
$\{c,c_i\}=0$ for all $c_i$, so each $c_i\in Z(C)=\kk$ and
$z\in B\otimes1$. The converse is clear.

(2) If $z\in Z(B\otimes C)$, then $z\in B\otimes1$ by (1), say $z=b\otimes1$.
For $b'\in B$ we have $\{b'\otimes1,b\otimes1\}=\{b',b\}\otimes1$, so
$b\in Z(B)=\kk$.

(3) Let $0\neq z\in Z(A)$ and choose integer $e \in \Bbb{Z} $ with
$z\in\F^c_{-e}(A)\setminus\F^c_{-e+1}(A)$. Recalling that 
$\gr_{\F^c}P_{\Omega-\xi}\cong P_\Omega$, 
let $\bar z\in(P_\Omega)_e$ be its
leading form. For every $a\in A$ with leading form $\bar a$ we have $\{z,a\}=0$,
hence $\{\bar z,\bar a\}=0$ in $P_\Omega$. As the leading forms $\bar a$ generate
$P_\Omega$, we get $\bar z\in Z(P_\Omega)\subseteq Z(\Q(P_\Omega))=\kk$ by
(P\ref{P3}). Hence $e=0$ and $z\in\F^c_0(A)=\kk$.

The last assertion follows from (2) and (3) by induction on $|U|$.
\end{proof}

\begin{lemma}\label{lem:large}
Let $A\in\PP_{n,\xi}$ with $n\geq1$, and let $\F$ be a good negatively-$\N$
$w$-filtration of $A$ with $w\leq n$. If $\F$ is nontrivial, then $w=n$ and
$\F=\F^c$.
\end{lemma}

\begin{proof}
Since $\F_{i+j-w}\subseteq\F_{i+j-n}$ for $w\leq n$, the filtration $\F$ is also
an $n$-filtration, so $\F=\F^c$ by (P\ref{P1}). Suppose $w<n$. Let $\Omega$ be
the potential of $A$. We have $\Omega_z\neq0$: otherwise $\Omega\in\kk[x,y]$ and
$\kk[x,y,z]/(\Omega_x,\Omega_y,\Omega_z)=\kk[x,y]/(\Omega_x,\Omega_y)\otimes\kk[z]$
would be infinite dimensional. Let $x,y$ be the images of the variables in $A$;
they lie in $\F^c_{-1}$ and $\{x,y\}$ is the class of $\Omega_z$, a nonzero
homogeneous polynomial of degree $n+2$. If it had a representative $f$ of degree
$\leq n+1$, then $\Omega_z-f\in(\Omega-\xi)$ would be a polynomial of degree
$\leq n+2<n+3$ in a principal ideal generated by a polynomial of degree $n+3$, so
$\Omega_z=f$, a contradiction. Hence
$\{x,y\}\in\F^c_{-(n+2)}\setminus\F^c_{-(n+1)}$. But (F4) for $w<n$ would give
$\{x,y\}\in\F^c_{-2-w}\subseteq\F^c_{-(n+1)}$, a contradiction.
\end{proof}

\section{Classification of the filtrations}

\begin{notation}\label{not}
Fix integers $ w \geq 2$, $d\geq1$, i.s.\ potentials $\Omega_1,\dots,\Omega_d$ with
$\deg\Omega_j=n_j+3$, $n_j\geq2$, and $\xi_1,\dots,\xi_d\in\kk$. Set
\[
A_j:=P_{\Omega_j-\xi_j},\qquad P:=A_1\otimes\cdots\otimes A_d,\qquad
w :=\min_jn_j, \qquad G:=\{j:\ n_j=w \}.
\]
Write $[d]=\{1,\dots,d\}$. For $U\subseteq[d]$ put $A_U:=\bigotimes_{j\in U}A_j$
and $P_U:=\bigotimes_{j\in U}P_{\Omega_j}$, with $A_\emptyset=\kk$, and write
$U^c=[d]\setminus U$. We regard each $A_U$ as a Poisson subalgebra of $P$.   
\end{notation}

For each nonempty $S\subseteq G$ define the subspaces
\[
\Hc^S_i:=\sum_{\substack{(p_j)_{j\in S}\in\Z^S\\ \sum_{j\in S}p_j=i}}\
\Big(\bigotimes_{j\in S}\F^c_{p_j}(A_j)\Big)\otimes A_{S^c},\qquad i\in\Z .
\]
Since $\F^c_p(A_j)=0$ for $p\geq1$, the sum is finite for each $i$, $\Hc^S_i=0$
for $i\geq1$, and $\Hc^S_0=\kk\otimes A_{S^c}=A_{S^c}$.

\begin{lemma}\label{lem:three}
For every nonempty $S\subseteq G$, $\Hc^S$ is a nontrivial good
negatively-$\N$ $w$-filtration of $P$. Moreover
\[
\Hc^S_0=A_{S^c},\qquad \gr_{\Hc^S}P\cong P_S\otimes A_{S^c}.
\]
\end{lemma}

\begin{proof}
(F1)--(F3) of Defination \ref{2.1},  and the formulas for $\Hc^S_0$ and for $\gr$ are standard for
tensor products of filtered vector spaces. The graded algebra is a tensor
product of domains over the algebraically closed field $\kk$, hence a domain,
so $\Hc^S$ is good. It is nontrivial because $\Hc^S_0=A_{S^c}\neq P$.
For (F4) use the Leibniz expansion: for pure tensors $a=\bigotimes a_j$ and
$a'=\bigotimes a'_j$,
\[
\{a,a'\}= \sum_{k=1}^d a_1 a_1'  + ...  + \{a_k,a'_k\}+ ... + a_da_d' .
\]
Let $a\in\Hc^S_i$ and $a'\in\Hc^S_{i'}$ be such pure tensors, with
$a_j\in\F^c_{p_j}(A_j)$ and $a'_j\in\F^c_{p'_j}(A_j)$ for $j\in S$. For
$k\in S$ we have $n_k=w$ because $S\subseteq G$, so
$\{a_k,a'_k\}\in\F^c_{p_k+p'_k-w}(A_k)$ and $a_ka'_k\in\F^c_{p_k+p'_k}(A_k)$. 
 For $k\notin S$, we have $\{a_k,a'_k\}, a_ka'_k\in A_{S^c}$. Consequently 
 $ \{a,a'\} \in  \Hc^S_{i+i'-w}$.
  This gives (F4). 
\end{proof}

Let $\nu_S$ denote the $w$-valuation corresponding to $\Hc^S$.  
For nonempty $S\subseteq G$, let $\nu_S\colon P\to\Z\cup\{\infty\}$ be the
$w$-valuation corresponding to $\Hc^S$ under \cite[Lemma~2.6]{HTWZ}, i.e.
\[
\nu_S(a)=\max\{i:\ a\in\Hc^S_i\}\quad(a\neq0),\qquad\nu_S(0)=\infty .
\]
By Lemma~\ref{lem:three} it is a negatively-$\N$ $w$-valuation. 


\begin{theorem}\label{thm:classification}
Every nontrivial good negatively-$\N$ $w$-filtration of $P$ is equal to
$\Hc^S$ for exactly one nonempty $S\subseteq G$.
\end{theorem}

\begin{proof}
Uniqueness of $S$ follows from $\Hc^S_0=A_{S^c}$ and $A_U=A_V\iff U=V$.

Let $\Hc$ be a nontrivial good negatively-$\N$ $w$-filtration of $P$. Its
restriction $\Hc|_{A_j}$, given by $(\Hc|_{A_j})_i=\Hc_i\cap A_j$, is a
negatively-$\N$ $w$-filtration of $A_j$. It is good, because
$\gr_{\Hc|_{A_j}}A_j$ embeds into the domain $\gr_\Hc P$. Since $w\leq n_j$ for
all $j$, Lemma~\ref{lem:large} applies in the following form: if $j\notin G$
then $n_j>w$ and $\Hc|_{A_j}$ is trivial; if $j\in G$ then $\Hc|_{A_j}$ is
trivial or equal to $\F^c$, which in later case $ n_j = w$. Let
\[
S:=\{j\in G:\ \Hc|_{A_j}=\F^c\}.
\]
For $j\notin S$ we have $A_j\subseteq\Hc_0$. If $S=\emptyset$ then, since $\Hc_0$
is a subalgebra and the $A_j$s  generate $P$, we get $\Hc_0=P$, contradicting
nontriviality. So $S\neq\emptyset$, and $A_{S^c}\subseteq\Hc_0$.

\smallskip\noindent\emph{Step 1: $\Hc^S\subseteq\Hc$.} 

A generator
$\bigotimes_{j\in S}a_j\otimes b$ of $\Hc^S_i$, with $a_j\in\F^c_{p_j}(A_j)$,
$\sum p_j=i$ and $b\in A_{S^c}$, satisfies $a_j\in\Hc_{p_j}$ (because
$\Hc|_{A_j}=\F^c$, recalling also  that  $ n_j = w$ ) and $b\in\Hc_0$. By (F3) the generator lies in $\Hc_i$.

\smallskip\noindent\emph{Step 2:  $\Hc=\Hc^S$ }

By Step 1,
(P\ref{P5}) and Lemma~\ref{lem:three} there is a graded Poisson morphism
\[
\psi\colon P_S\otimes A_{S^c}\cong\gr_{\Hc^S}P\longrightarrow\gr_\Hc P .
\]
which  is identity when it is restricted to 
$A_{S^c}$.   Recall also 
from  Notation  \ref{not}, that $P_S:=\bigotimes_{j\in S}P_{\Omega_j}$.
To show that $\Hc=\Hc^S$, using (P\ref{P5}), it is enough to see that $\psi$ is injective. 
Suppose $\ker\psi\neq0$, which is a Poisson ideal of
$P_S\otimes A_{S^c}$. 
 By (P\ref{P3}) the Poisson
center of $\Q(P_{\Omega_j})$ is $\kk$ for each $j$, so Lemma~\ref{lem:pure}
(with $P_{\Omega_j}$, $j\in S$, as $A_i$ and $B=A_{S^c}$) shows that
$\ker\psi$ contains a pure tensor
\[
\bigotimes_{j\in S}a_j\otimes b,\qquad 0\neq a_j\in P_{\Omega_j},\ 0\neq b\in A_{S^c}.
\]
Let $ a' = \bigotimes_{j\in S}a_j$. Then $ 0 = \psi (a' \otimes b ) =  \psi  (a')  \psi (b) =  \psi  (a')  b  $. As $\gr_\Hc P$ is a domain, we conclude that $ \psi  (a') = 0$ and, consequently, for some $j$, we have $ \psi  (a_j) = 0$.

 Recall $P_{\Omega_j}=\gr_{\F^c}A_j=\bigoplus_e(P_{\Omega_j})_e$ with
$(P_{\Omega_j})_e=\F^c_{-e}(A_j)/\F^c_{-e+1}(A_j)$. If $\tilde a\in\F^c_{-e}(A_j)$,
then $\psi$ sends the class of $\tilde a$ to the class of $\tilde a$ in
$\Hc_{-e}/\Hc_{-e+1}$. 
Consequently, from $ \psi  (a_j) = 0$, we conclude that there is integer $e$ and nonzero  $a \in (P_{\Omega_j})_e $ such that $\psi  (a) = 0$. We can write  $ a = 
\tilde a + \F^c_{-e + 1}(A_j)$, where
$\tilde a\in\F^c_{-e}(A_j) \setminus 
\F^c_{-e + 1}(A_j)$.

Then, by the definition of \(\psi\), we have
\[
\psi(a)=\tilde a+\Hc_{-e+1}.
\]
Thus, from \(\psi(a)=0\), we have
\[
\tilde a\in\Hc_{-e+1}\cap A_j
=\F^c_{-e+1}(A_j),
\]
which is a contradiction. Hence, \(\psi\) is injective, and therefore \(\Hc=\Hc^S\).

\end{proof}

\section{A rank invariant}\label{sec:rank}

Let Let $A$ be a Poisson domain (not necessary the one in previous section)  and $N$ be an even integer and let $g=(g_1,\dots,g_N)\in A^N$. The bracket of two
elements of $A$ lies in $A$, so
\[
M(g):=\big(\{g_i,g_j\}\big)_{1\leq i,j\leq N}
\]
is an $N\times N$ skew-symmetric matrix with entries in the commutative ring $A$.
Its determinant
\[
D(g):=\det M(g)\in A
\]
is built from the entries by sums and products, hence lies in $A$. (Only even
$N$ matter: the determinant of an odd skew-symmetric matrix is $0$.)

The Leibniz formula for the determinant, $\det M=\sum_{\sigma\in S_N}
\operatorname{sgn}(\sigma)\prod_iM_{i,\sigma(i)}$, gives
\begin{equation}\label{eq:leibniz-det}
D(g)=\sum_{\sigma\in S_N}\operatorname{sgn}(\sigma)\prod_{i=1}^N\{g_i,g_{\sigma(i)}\}.
\end{equation}
(This is unrelated to the Leibniz \emph{rule} for the Poisson bracket.)

Let $\nu$ be a $w$-valuation on $A$ with filtration $\Hc$. Fix $\sigma\in S_N$. By
axioms (2),  (3) and (5) of Definition \ref{defofv},
\[
\nu \Big( \operatorname{sgn}(\sigma) \prod_{i=1}^N\{g_i,g_{\sigma(i)}\}\Big)=\sum_{i=1}^N\nu\big(\{g_i,g_{\sigma(i)}\}\big)
\geq\sum_{i=1}^N\big(\nu(g_i)+\nu(g_{\sigma(i)})-w\big)=2\sum_{i=1}^N\nu(g_i)-Nw,
\]
where,  in the last equality,  we used that $\sigma$ is a permutation, so $\sum_{i=1}^N\nu(g_{\sigma(i)})=\sum_{i=1}^N\nu(g_i)$.
By axiom (4) the valuation of the sum \eqref{eq:leibniz-det} is at least the
minimum over $\sigma$. Hence
\begin{equation}\label{eq:ineq}
\nu(D(g))\;\geq\;2\sum_{i=1}^N\nu(g_i)-Nw .
\end{equation}


We say that $\nu$ is \emph{exact on $g$} if equality holds in \eqref{eq:ineq}.
To test this, suppose all $g_i\neq0$ and let $\bar g_i\in\gr_\nu A$ be the
leading form of $g_i$, the class of $g_i$ in $\Hc_{\nu(g_i)}/\Hc_{\nu(g_i)+1}$.
Put $e:=2\sum_i\nu(g_i)-Nw$. For $x\in\Hc_a$ write $[x]_a$ for its class in
$\Hc_a/\Hc_{a+1}$. We use two facts about $\gr_\nu A$:
\begin{enumerate}[(i)]
\item for $x\in\Hc_a$ and $y\in\Hc_b$, $[x]_a[y]_b=[xy]_{a+b}$ (this is the
definition of the product in $\gr_\nu A$, well defined by (F3));
\item for $x,y\in\Hc_e$, $[x]_e+[y]_e=[x+y]_e$ and $-[x]_e=[-x]_e$.
\end{enumerate}
Put $a_{ik}:=\nu(g_i)+\nu(g_k)-w$. By (F4), $\{g_i,g_k\}\in\Hc_{a_{ik}}$, and by the
definition of the bracket of $\gr_\nu A$, $\{\bar g_i,\bar g_k\}=[\{g_i,g_k\}]_{a_{ik}}$
(this class may be $0$). For $\sigma\in S_N$ put
$T_\sigma:=\prod_i\{g_i,g_{\sigma(i)}\}$. Since $\sigma$ is a permutation,
\[
\sum_ia_{i\sigma(i)}=\sum_i\nu(g_i)+\sum_i\nu(g_{\sigma(i)})-Nw=e
\quad\text{for every }\sigma,
\]
so $T_\sigma\in\Hc_e$ for every $\sigma$ by (F3), and by (i),
$\prod_i\{\bar g_i,\bar g_{\sigma(i)}\}=[T_\sigma]_e$. Computing the determinant in
the commutative ring $\gr_\nu A$ by the Leibniz formula and using (ii), we get
\[
\det\big(\{\bar g_i,\bar g_j\}\big)=\sum_\sigma\operatorname{sgn}(\sigma)[T_\sigma]_e
=\Big[\sum_\sigma\operatorname{sgn}(\sigma)T_\sigma\Big]_e=[D(g)]_e ,
\]
where $D(g)\in\Hc_e$ because all $T_\sigma\in\Hc_e$. (It is essential here that all
terms have the \emph{same} degree $e$; otherwise they could not be added into one
class.) In other words,
\begin{equation}\label{eq:class}
\det\big(\{\bar g_i,\bar g_j\}\big)_{i,j}=\text{the class of }D(g)\text{ in }\Hc_e/\Hc_{e+1}.
\end{equation}
Since $D(g)\in\Hc_e$, we have $\nu(D(g))\geq e$, and $\nu(D(g))=e$ holds if and
only if $D(g)\notin\Hc_{e+1}$, that is, if and only if the class \eqref{eq:class}
is nonzero. In particular, if the determinant of the leading forms is nonzero, then
$D(g)\in\Hc_e\setminus\Hc_{e+1}$, so $\nu(D(g))=e$ and $\nu$ is exact on $g$; and
if it is zero, then $D(g)\in\Hc_{e+1}$ and $\nu(D(g))>e$. Consequently,
\begin{equation}\label{eq:exact-crit} \tag{E2}
\nu\text{ is exact on } g\iff \det\big(\{\bar g_i,\bar g_j\}\big)_{i,j}\neq0
\text{ in }\gr_\nu P.
\end{equation}

\begin{lemma}\label{lem:transport}
Let $\phi$ be an injective Poisson endomorphism of $A$, and let $\nu,\nu'$ be
$w$-valuations with $\nu\circ\phi=\nu'$. If $\nu'$ is exact on $g$, then $\nu$
is exact on $\phi(g):=(\phi(g_1),\dots,\phi(g_N))$.
\end{lemma}

\begin{proof}
Since $\phi$ is a Poisson algebra morphism, $\phi(D(g))=D(\phi(g))$. Hence
\[
\nu(D(\phi g))=\nu'(D(g))=2\sum\nu'(g_i)-Nw=2\sum\nu(\phi g_i)-Nw. \qedhere
\]
\end{proof}

{\it From now on, we come back to the setting of Section 3.}

\begin{lemma}\label{lem:exact}
Let $S\subseteq G$ be nonempty, and let $\nu_S$ be the valuations of
$\Hc^S$ of $P = A_1\otimes\cdots\otimes A_d$ defined in Section~3.
\begin{enumerate}[\rm(1)]
\item $\nu_S$ is exact on the tuple
$g_S:=(x_{j_1}=:g_1, y_{j_1}:=g_2, \dots,x_{j_m} =:g_{2m-1},y_{j_m} =:g_{2m})\in P^{2m}$, where
$S=\{j_1<\dots<j_m\}$ (so $m=|S|$ and $g_S$ has $2|S|$ entries, two for each
$j\in S$), and $x_j,y_j\in A_j$ denote the images of $x,y$ in $A_j$.

\item $\nu_S$ is not exact on any $g\in(P\setminus\{0\})^N$ with $N>2|S|$.
\end{enumerate}
\end{lemma}

\begin{proof}
(1) The elements $x_j,y_j$ lie in $\Hc^ S_{-1}\setminus\Hc^ S_0$ for $j\in S$, since
they are nonconstant elements of $A_j$ and $A_j\cap A_{S^c}=\kk$. Recall that $P_S=\bigotimes_{j\in S}P_{\Omega_j}$. So
$\nu_S(x_j)=\nu_S(y_j)=-1$, and their leading forms in
$\gr_{\Hc^S}P=P_S\otimes A_{S^c}$ are again indicated by 
$x_j,y_j$,   the images of $x,y$ in $P_{\Omega_j}$.  We compute the
matrix $\big(\{\bar g_i,\bar g_j\}\big)_{i, j}$ of the leading forms of $g_S$ in
$\gr_{\Hc^S}P$. 
  The followings happen: 
\begin{itemize}
\item  In $P_{\Omega_j}$ we have
$\{x_j,y_j\}=\Omega_{j,z}$, where $\Omega_{j,z}:=\partial\Omega_j/\partial z$, hence
$\{y_j,x_j\}=-\Omega_{j,z}$, and $\{x_j,x_j\}=\{y_j,y_j\}=0$.
\item   { When $j\neq k$, we have} 
$\{x_j,x_k\}=\{x_j,y_k\}=\{y_j,x_k\}=\{y_j,y_k\}=0$.
\end{itemize}
Thus $\big(\{\bar g_i,\bar g_j\}\big)_{i, j}$ is block diagonal with $|S|$ blocks of size $2$, namely
$\left(\begin{smallmatrix}0&\Omega_{j,z}\\-\Omega_{j,z}&0\end{smallmatrix}\right)$
for $j\in S$. Hence the determinant is $\prod_{j\in S}\Omega_{j,z}^2$, which is nonzero, recall that 
$\Omega_j$s  are  {i.s.\
potential}. 
 Now (1) follows from \eqref{eq:exact-crit}.

(2) Let $g=(g_1,\dots,g_N) \in(P\setminus\{0\})^N$ with all $g_i\neq0$ and $N>2|S|$, and let
$\bar g_i\in\gr_{\nu_S}P$ be the leading forms. By \eqref{eq:exact-crit} it
suffices to show $\det(\{\bar g_i,\bar g_j\})_{i, j}=0$.
By Lemma~\ref{lem:three}, $\gr_{\nu_S}P=P_S\otimes A_{S^c}$. Showing 
$P_{\Omega_j}=\kk[x_j,y_j,z_j]/(\Omega_j)$,  we have the $\kk$-algebra 
$
R:=A_{S^c}[x_j,y_j,z_j:\ j\in S]$, which carries a natural Poisson algebra structure with \(A_{S^c}\) contained in its Poisson center. The Poisson bracket is induced by the Poisson brackets on the algebras \(\kk[x_j,y_j,z_j]_{\Omega_j}\) described in \ref{q1}. More explicitly, for each \(j\in S\), let
\[
\nabla_j=(\partial_{x_j},\partial_{y_j},\partial_{z_j})
\]
and set
\[
\Pi_j:=\begin{pmatrix}
0&\Omega_{j,z}&-\Omega_{j,y}\\
-\Omega_{j,z}&0&\Omega_{j,x}\\
\Omega_{j,y}&-\Omega_{j,x}&0
\end{pmatrix}.
\]
Thus,
\[
\{x_j,y_j\}=\Omega_{j,z},\qquad
\{y_j,z_j\}=\Omega_{j,x},\qquad
\{z_j,x_j\}=\Omega_{j,y}.
\]

Then for $f,h\in R$,
\[
\{f,h\}=\sum_{j\in S}(\nabla_jf)\ \Pi_j\ (\nabla_jh)^{T}.
\]

We can now view \(\gr_{\nu_S}P\) as a Poisson algebra quotient of \(R\), via the Poisson algebra homomorphism
\[
\theta:R\longrightarrow\gr_{\nu_S}P.
\]
Choose lifts \(f_1,\dots,f_N\in R\) of \(\bar g_1,\dots,\bar g_N\), respectively, so that \(\theta(f_i)=\bar g_i\). Let \(J\) be the \(N\times 3|S|\) matrix whose \(a\)-th row is the concatenation of the gradients \(\nabla_j f_a\), for \(j\in S\), and let
\[
\Pi:=\operatorname{diag}(\Pi_j)_{j\in S}
\]
be the corresponding \(3|S|\times 3|S|\) block-diagonal matrix. Then
\[
\bigl(\{f_a,f_b\}\bigr)_{a,b}=J\Pi J^T,
\]
and hence
\[
\det\bigl(\{\bar g_a,\bar g_b\}\bigr)_{a,b}
=
\theta\left(\det\bigl(\{f_a,f_b\}\bigr)_{a,b}\right).
\]

Each $\Pi_j$ is a skew-symmetric matrix of odd size $3$, so
$\det\Pi_j=0$ and $\operatorname{rank}\Pi_j\leq2$. Since $\Pi$ is block diagonal,
$\operatorname{rank}\Pi\leq2|S|$ over the fraction field of $R$. Hence
\[
\operatorname{rank}(J\Pi J^{T})\leq\operatorname{rank}\Pi\leq2|S|<N,
\]
so the $N\times N$ matrix $J\Pi J^{T}$ is singular, i.e.\ its determinant is $0$ in
the fraction field of $R$, hence in $R$. Taking  $ \theta$ gives
$\det(\{\bar g_a,\bar g_b\})=0$. So $\nu_S$ is not exact on $g$. \end{proof}

\section{Proof of the Main Theorem}\label{sec:proof}

We prove the main Theorem 
by induction on the number $r$ of distinct values among degrees 
$\deg\Omega_1,\dots,\deg\Omega_d$, for all $d$.  
Keep Notation~\ref{not}, assume the theorem holds for all tensor products with
fewer than $r$ distinct degrees (this is vacuous for $r=1$), and let
$\phi\colon P\to P$ be an injective Poisson algebra endomorphism.

Let $S\subseteq G$ be nonempty. By Lemma~\ref{lem:pullback},
$\nu_S\circ\phi$ is a negatively-$\N$ $w$-valuation.

\smallskip\noindent\emph{(a) $\nu_S\circ\phi$ is not trivial.} 

Proof (a): If it were,
Lemma~\ref{lem:pullback} would give $ P=A_1\otimes\cdots\otimes A_d  \cong \phi(P)\subseteq\F_0(\nu_S)=A_{S^c} =  \bigotimes_{j\notin S}A_j$. This is
impossible, since $\phi$ is injective and
$\trdeg P=2d>2(d-|S|)=\trdeg A_{S^c}$.

By (a) and Theorem~\ref{thm:classification},
for the nonempty $S\subseteq G$,   there is a  unique nonempty $T\subseteq G$
with $\nu_S\circ\phi=\nu_T$.   
 We write $T=:f(S)$. Thus
\[
f\colon\{\text{nonempty subsets of }G\}\longrightarrow\{\text{nonempty subsets of }G\},
\qquad f(S)=T\iff\nu_S\circ\phi=\nu_T ,
\]
is a well-defined map. 
 By
Lemma~\ref{lem:pullback},
\begin{equation}\label{eq:incl}
\phi(A_{T^c})=\phi(\F_0(\nu_T))\subseteq\F_0(\nu_S)=A_{S^c}.
\end{equation}

\smallskip\noindent\emph{(b) $|f(S)|=|S|$.}

Proof (b): Put $T=f(S)$. From \eqref{eq:incl}
and injectivity of $\phi$, comparing transcendence degrees gives
$2(d-|T|)\leq2(d-|S|)$, that is, $|T|\geq|S|$. On the other hand,
by Lemma~\ref{lem:exact}(1), $\nu_T$ is exact on $g_T$, a tuple of length
$2|T|$ of nonzero elements. By Lemma~\ref{lem:transport}, $\nu_S$ is exact on
$\phi(g_T)$, which also consists of nonzero elements and has length $2|T|$. By
Lemma~\ref{lem:exact}(2), $2|T|\leq2|S|$. Hence $|T|=|S|$.

\smallskip\noindent\emph{(c) $f$ is injective on singletons of $G$.}

Proof (c):
Suppose
$f(\{c\})=f(\{c'\})=T$ with $c\neq c'$ in $G$. Then $|T|=1$ by (b), and
\eqref{eq:incl} gives
\[
\phi(A_{T^c})\subseteq A_{\{c\}^c}\cap A_{\{c'\}^c}=A_{\{c,c'\}^c},
\]
whose transcendence degree is $2(d-2)<2(d-1)=\trdeg A_{T^c}$. This contradicts the
injectivity of $\phi$. This proves Part (c). 

\smallskip
By (b) and (c), $f(\{c\})=\{\tau(c)\}$ for a permutation $\tau$ of the finite set
$G$, and \eqref{eq:incl} reads
\begin{equation}\label{eq:perm}
\phi\big(A_{\{\tau(c)\}^c}\big)\subseteq A_{\{c\}^c}\qquad(c\in G).
\end{equation}

\smallskip\noindent\emph{(d) $\phi(A_{G^c})=A_{G^c}$.}

Proof (d):
If $G^c=\emptyset$ there
is nothing to prove. Otherwise, intersecting the left sides of \eqref{eq:perm}
over $c\in G$ gives $A_{G^c}$ (as $\tau$ is a permutation of $G$), and
intersecting the right sides gives $A_{G^c}$ as well. Hence
$\phi(A_{G^c})\subseteq A_{G^c}$. Thus $\phi$ restricts to an injective Poisson
endomorphism of $A_{G^c}=\bigotimes_{j\notin G}A_j$. This tensor product has
exactly $r-1$ distinct degrees of $\deg\Omega_j$s , so it is Dixmier by the induction hypothesis, and
$\phi(A_{G^c})=A_{G^c}$.

\smallskip\noindent\emph{(e) $\phi(A_k)=A_{\tau^{-1}(k)}$ for each $k\in G$.}

Proof (e):
Let $c:=\tau^{-1}(k)$. For $c'\in G\setminus\{c\}$ we have $\tau(c')\neq k$, so
$A_k\subseteq A_{\{\tau(c')\}^c}$, and \eqref{eq:perm} gives
$\phi(A_k)\subseteq A_{\{c'\}^c}$. Intersecting over $c'\in G\setminus\{c\}$ yields
\[
\phi(A_k)\subseteq A_{\{c\}\cup G^c}=A_c\otimes A_{G^c}.
\]
Moreover $\phi(A_k)$ Poisson commutes with $\phi(A_{G^c})=A_{G^c}$, because
$A_k$ and $A_{G^c}$ commute and $\phi$ is a Poisson morphism. By
Lemma~\ref{lem:center}(1), applied with $B=A_c$ and $C=A_{G^c}$ (note
$Z(C)=\kk$ by Lemma~\ref{lem:center}), we get $\phi(A_k)\subseteq A_c$. So $\phi$
restricts to an injective Poisson morphism $A_k\to A_c$, where $A_k\in\PP_{n,\xi_k}$
and $A_c\in\PP_{n,\xi_c}$ have the \emph{same} $n\geq2$, note that both $k, c$ are in $G$. Therefore by  (P\ref{P2}),
$\phi(A_k)=A_c$.

\smallskip
By (d) and (e), $\phi(P)$ contains $A_j$ for every $ 1\leq j \leq d$. These generate $P$, so
$\phi$ is surjective. This completes the induction and the proof. \qed

\begin{remark}
(1) For $r=1$ all degrees are equal, $G=[d]$ and $G^c=\emptyset$, so (d) and the
centralizer argument in (e) are void. For pairwise distinct degrees, $|G|=1$ at
each stage of the induction, and the proof reduces to peeling off the factor of
smallest degree; this recovers \cite[Theorem~0.2]{HNTWWZ}.

(2) The choice $w=\min_j(\deg\Omega_j-3)$ is what makes the method work. For this
$w$ the Adams filtration of a factor of larger degree is not a $w$-filtration
(Lemma~\ref{lem:large}), so the nontrivial filtrations are indexed by subsets of
$G$ only, and the rank invariant applies to them.

(3) The argument does not address \cite[Question~0.3(2)]{HNTWWZ} (finiteness of
the automorphism group).
\end{remark}

\subsection*{Declaration of AI assistance}
This work is mostly human-authored, and the author takes full responsibility for the mathematical correctness and final content of the paper.
During the preparation of this paper, the authors used Claude to refine the language, improve the presentation, and assist with the preparation of \LaTeX{} text.

\subsection*{Acknowledgements}
The author would like to thank James Zhang for introducing her to the topic through joint projects \cite{HNWZ, HNTWWZ}. She is also grateful to Xin Tang for several helpful comments that contributed to her understanding of the work \cite{HTWZ}. This research was funded in whole or in part by the Austrian Science Fund (FWF) [Grant DOI 10.55776/P36742]. 


\begin{thebibliography}{9}
\bibitem{Alp} L.~Alp\"oge, \emph{An explicit counterexample to the Jacobian conjecture}, announcement, July 2026.

\bibitem{Bav} V.~Bavula, \emph{The Jacobian conjecture ${2n}$ implies the Dixmier problem $n$}, arXiv:math/0512250.

\bibitem{BKK} A.~Belov-Kanel and M.~Kontsevich, \emph{The Jacobian conjecture is stably equivalent to the Dixmier conjecture}, Mosc.\ Math.\ J.\ \textbf{7} (2007), 209--218.

\bibitem{Dix} J.~Dixmier, \emph{Sur les alg\`ebres de Weyl}, Bull.\ Soc.\ Math.\ France \textbf{96} (1968), 209--242.

\bibitem{Gao} S.~Gao, \emph{Counterexamples to the Jacobian conjecture in dimensions greater than two}, arXiv:2608.00222.

\bibitem{HNTWWZ}
H.-D.~Huang, Z.~Nazemian, X.~Tang, X.-T.~Wang, Y.-H.~Wang, and J.J.~Zhang,
\emph{Relative Dixmier property for Poisson algebras}, preprint (2025).

\bibitem{HNWZ}
H.-D.~Huang, Z.~Nazemian, Y.-H.~Wang, and J.J.~Zhang,
\emph{Relative cancellation},  Proc.\ Amer.\ Math.\ Soc., 2026
arXiv:2503.10083.

\bibitem{HTWZ}
H.-D.~Huang, X.~Tang, X.-T.~Wang, and J.J.~Zhang,
\emph{Poisson valuations}, J.\ Algebra \textbf{683} (2025), 1--59.

\bibitem{Tsu} Y.~Tsuchimoto, \emph{Endomorphisms of Weyl algebra and $p$-curvatures}, Osaka J.\ Math.\ \textbf{42} (2005), 435--452.



\end{thebibliography}
\end{document}